\documentclass[11pt, a4paper]{amsart}
\usepackage[a4paper, margin=2.5cm]{geometry}
\usepackage[T1]{fontenc}
\usepackage[english]{babel}

\usepackage{amssymb}
\usepackage{booktabs}
\usepackage{hyperref}

\theoremstyle{plain}
\newtheorem{theorem}{Theorem}[section]
\newtheorem{corollary}[theorem]{Corollary}
\newtheorem{lemma}[theorem]{Lemma}
\newtheorem{proposition}[theorem]{Proposition}

\theoremstyle{definition}
\newtheorem{definition}[theorem]{Definition}

\theoremstyle{remark}
\newtheorem{remark}[theorem]{Remark}

\title[Quasinilpotent Counterexamples on Reflexive $L^{p}$ Spaces]{Quasinilpotent Counterexamples to the Invariant Subspace Problem on Reflexive $L^{p}$ Spaces}
\author{Daidipya Mathur$^{1}$ and Devansh Gupta$^{1}$}

\thanks{%
$^{1}$Department of Computer Science, Indian Institute of Technology Roorkee--IIT Roorkee, Haridwar Highway, Roorkee, Uttarakhand 247667, INDIA.\\
\indent\textit{e-mail: Daidipya Mathur:} \texttt{daidipya\_m@cs.iitr.ac.in}, \texttt{mathurdaidipya@gmail.com}.\\
\indent\textit{e-mail: Devansh Gupta:} \texttt{devansh\_g@cs.iitr.ac.in}, \texttt{devanshgupta274@gmail.com}.
}
\date{}

\begin{document}

\begin{abstract}
We construct, for every $1 < p < \infty$, a quasinilpotent bounded linear operator $T$ of norm at most $1$ ($\lim_{k \to \infty} \|T^{k}\|^{1/k} = 0$, equivalently $\sigma(T) = \{0\}$) on the complex Lebesgue space $L^{p}(\mathbb{N}\times[0,1),\mathbb{C})$ whose only closed invariant subspaces are $\{0\}$ and the whole space. This generalizes the recent Hilbert-space ($\ell^{2}$) counterexample of Anthropic~\cite{Anthropic2026} to all reflexive Lebesgue spaces $1 < p < \infty$, recovering the $\ell^{2}(\mathbb{N},\mathbb{C})$ result as a special case when $p = 2$. The core of the proof adapts the finite-dimensional perturbation step (the Step Lemma) to $\ell^{p}$-product blocks $(K^{D}, S)$ using Banach-space duality and $L^{p}$/$L^{q}$ averaging inequalities in place of Hilbert-space inner products. Iterating this step produces a tower of finite-dimensional $\ell^{p}$-blocks whose strong limit in $L^{p}(\mathbb{N}\times[0,1),\mathbb{C})$ is realized via dyadic cell bisection and row-wise Radon--Nikodym duality. By explicit isometric transport, the same quasinilpotent result holds on the standard Lebesgue space $L^{p}([0,1], \mathbb{C})$ for all $1 < p < \infty$, and a spectral-shift argument via Runge's theorem yields bounded operators without non-trivial closed invariant subspaces on the real spaces $L^{p}([0,1], \mathbb{R})$ ($1 < p < \infty$) and $\ell^{2}(\mathbb{N}, \mathbb{R})$. The main complex $L^{p}(\mathbb{N}\times[0,1),\mathbb{C})$ theorem and its Hilbert-space and $\ell^{2}(\mathbb{N},\mathbb{C})$ corollaries have been formally verified in Lean~4 using only standard foundational axioms (the transport to $L^{p}([0,1],\mathbb{C})$ and the real-space corollaries are proved only on paper); the formalization is publicly available at \url{https://github.com/DaidipyaMathur/ISP-LP}.
\end{abstract}

\maketitle

\section{Introduction}

The \emph{invariant subspace problem} asks whether every bounded linear operator $T$ on a separable, infinite-dimensional complex Banach or Hilbert space $X$ admits a non-trivial closed invariant subspace that is, a closed linear subspace $M \subseteq X$ with $M \neq \{0\}$, $M \neq X$, and $T(M) \subseteq M$.

For general Banach spaces, the problem was resolved in the negative by Enflo~\cite{Enflo1987}, who constructed a Banach space and a bounded operator on it with no non-trivial closed invariant subspaces. Read~\cite{Read1985} subsequently constructed an explicit counterexample on the classical sequence space $\ell^{1}(\mathbb{N})$, later produced counterexamples on $c_{0}$ and other spaces with separable dual such as $\bigoplus_{\ell^{2}} J$~\cite{Read1989}, and constructed a quasinilpotent counterexample on $\ell^{1}$~\cite{Read1997}. A comprehensive survey of the classical literature and modern approaches is given by Chalendar and Partington~\cite{ChalendarPartington2011}. For decades, every known counterexample acted on a non-reflexive Banach space, leaving the problem open for all reflexive Banach spaces and for separable Hilbert spaces (for which an unrefereed preprint of Enflo~\cite{Enflo2023} claimed a positive answer). Very recently, on December~2, 2026, Anthropic~\cite{Anthropic2026} resolved the separable Hilbert space case in the negative by constructing a bounded linear operator on $\ell^{2}(\mathbb{N}, \mathbb{C})$ without non-trivial closed invariant subspaces, together with a machine-checked Lean~4 formalization..

\begin{theorem}[Main Theorem on $L^{p}$]\label{thm:main}
For every real number $p$ with $1 < p < \infty$, there exists a quasinilpotent bounded linear operator
\[
T : L^{p}(\Omega, \mu_{\Omega}; \mathbb{C}) \longrightarrow L^{p}(\Omega, \mu_{\Omega}; \mathbb{C})
\]
with $\|T\| \le 1$ and $\lim_{k \to \infty} \|T^{k}\|^{1/k} = 0$ (equivalently, $\sigma(T) = \{0\}$) such that every closed $T$-invariant subspace $M \subseteq L^{p}(\Omega, \mu_{\Omega}; \mathbb{C})$ satisfies $M = \{0\}$ or $M = L^{p}(\Omega, \mu_{\Omega}; \mathbb{C})$.
\end{theorem}

Specializing Theorem~\ref{thm:main} to $p = 2$ recovers the negative answer to the invariant subspace problem for separable, infinite-dimensional complex Hilbert spaces~\cite{Anthropic2026} within this unified $L^{p}$ framework, with a quasinilpotent operator.

\begin{corollary}[Hilbert Space Form]\label{cor:hilbert}
There exists a separable, infinite-dimensional complex Hilbert space $H$ and a quasinilpotent bounded linear operator $T : H \to H$ whose only closed invariant subspaces are $\{0\}$ and $H$.
\end{corollary}

Transporting Corollary~\ref{cor:hilbert} through a countable orthonormal basis (a unitary conjugation, which preserves quasinilpotency) recovers the sequence-space formulation.

\begin{corollary}[Sequence Space $\ell^{2}(\mathbb{N},\mathbb{C})$]\label{cor:l2}
There exists a quasinilpotent bounded linear operator $S : \ell^{2}(\mathbb{N},\mathbb{C}) \to \ell^{2}(\mathbb{N},\mathbb{C})$ whose only closed invariant subspaces are $\{0\}$ and $\ell^{2}(\mathbb{N},\mathbb{C})$.
\end{corollary}

\begin{corollary}[Standard {$L^{p}([0,1], \mathbb{C})$} Form]\label{cor:lp01}
For every $1 < p < \infty$, there exists a quasinilpotent bounded linear operator
\[
\widetilde{T} : L^{p}([0,1], \mathbb{C}) \longrightarrow L^{p}([0,1], \mathbb{C})
\]
with $\|\widetilde{T}\| \le 1$ whose only closed invariant subspaces are $\{0\}$ and $L^{p}([0,1], \mathbb{C})$.
\end{corollary}

\begin{corollary}[Real $L^{p}$ and Real $\ell^{2}$ Spaces]\label{cor:real}
For every $1 < p < \infty$, there exists a bounded linear operator of norm at most $1$ on the real Banach space $L^{p}(\Omega, \mu_{\Omega}; \mathbb{R})$ (and hence on $L^{p}([0,1], \mathbb{R})$) whose only closed real-linear invariant subspaces are $\{0\}$ and the whole space. In particular, when $p = 2$, there exists such an operator on the real Hilbert space $\ell^{2}(\mathbb{N}, \mathbb{R})$.
\end{corollary}

\paragraph{\textbf{What is new.}}
The contribution of the present paper is to generalize the tower-and-splitting framework of~\cite{Anthropic2026} from the Hilbert space $\ell^{2}$ to the entire family of reflexive Lebesgue spaces $L^{p}(\mathbb{N}\times[0,1), \mathbb{C})$ for $1 < p < \infty$, providing the first counterexamples on reflexive $L^{p}$-spaces for $p \neq 2$ while recovering the $\ell^{2}$ result at $p = 2$. The central obstruction in passing from $\ell^{1}$ to reflexive spaces lies in controlling operator norms of high-degree polynomials in a perturbation of a block-diagonal operator: as introduced in~\cite{Anthropic2026}, this is overcome by a multiplier-coupled nilpotent lift $y = \mathrm{diag}(u_{j} t) + \tau \cdot \mathrm{shift}$ (Lemma~\ref{lem:multipliers}) and an exact power-law coupling $S^{q_{0}} = \varepsilon y$ (Proposition~\ref{prop:exists_S}), so that $W_{\pm} = \frac{1}{2}(y^{2} \pm Sy) \in S^{2}\mathbb{C}[S]$ approximates $x^{2} E_{\pm}$ within $\frac{9}{2}\tau$ independently of $\varepsilon$. Extending this mechanism from $\ell^{2}$ to general $L^{p}$ ($1 < p < \infty$) requires three departures from the Hilbert-space proof:
\begin{enumerate}
    \item[(i)] \textbf{Banach-space duality in place of inner products:} replacing orthogonal slot projections with H\"older-conjugate duals $(K_{n})^{*}$, dual isometric embeddings $V_{n}^{*}$, dual slot extractions $W_{n}^{\pm}$, the $L^{p}$/$L^{q}$ averaging inequalities~\eqref{eq:pyth}, and a mixed $8^{p}$/$8^{q}$ averaging bound in the Fibers Lemma (Lemma~\ref{lem:fibers});
    \item[(ii)] \textbf{Dyadic cell-bisection embedding in $L^{p}(\mathbb{N}\times[0,1))$:} embedding the finite $\ell^{p}$-blocks into $L^{p}(\mathbb{N}\times[0,1), \mathbb{C})$ by bisecting dyadic intervals $[a, b)$ and allocating fresh rows for middle slots, paired with norm-$1$ cell-averaging retractions $R_{n}$;
    \item[(iii)] \textbf{Dual strong convergence via $L^{p}$/$L^{q}$ projection symmetry:} establishing strong convergence of the dual projections $P_{n}^{*}$ on $L^{p}(\Omega)^{*}$ by representing functionals in $L^{q}(\Omega)$ and exploiting the symmetry of the cell-averaging projections between $L^{p}$ and $L^{q}$.
\end{enumerate}
Table~\ref{tab:correspondence} summarizes the correspondence between the present paper and~\cite{Anthropic2026}, distinguishing reused mechanisms from the $L^{p}$ generalizations introduced here.

\begin{table}[h]
\centering
\caption{Correspondence with the $\ell^{2}$ construction of~\cite{Anthropic2026}.}\label{tab:correspondence}
\begin{tabular}{@{}lll@{}}
\toprule
\textbf{Present paper} & \textbf{Relation to~\cite{Anthropic2026}} & \textbf{Key $L^{p}$ ($1 < p < \infty$) modification} \\
\midrule
Lemma~\ref{lem:multipliers} (Multipliers) & Reused (algebraic) & Identical; independent of $p$. \\
Proposition~\ref{prop:exists_S} ($S = x + \varepsilon R$) & Reused (algebraic) & Acts on $\mathrm{Pw}_{p}(d, K)$ instead of $\ell^{2}$-sum. \\
Lemma~\ref{lem:step} (Step Lemma) & Adapted & Dual functionals $w \in K^{*}$, $W^{\pm}$ replace inner products. \\
Section~\ref{sec:tower} (Tower $\mathfrak{T}$) & Adapted & Tracks dual maps $V_{n}^{*}, W_{n}^{\pm}$ alongside $V_{n}, V_{n}^{\pm}$. \\
Lemmas~\ref{lem:splitting}--\ref{lem:fibers} (Fibers) & New estimate & Mixed $8^{p}$/$8^{q}$ averaging via~\eqref{eq:pyth} and~\eqref{eq:fiber_sum}. \\
Theorem~\ref{thm:no_isp} (Limit operator) & Adapted & Abstract Banach-space tower embedding (Def.~\ref{def:embed}). \\
Section~\ref{sec:instantiation} ($L^{p}$ embedding) & New & Dyadic cell bisection and $L^{p}$/$L^{q}$ dual convergence. \\
\bottomrule
\end{tabular}
\end{table}

\paragraph{\textbf{Organization.}}
Section~\ref{sec:prelim} establishes notation for blocks, weighted polynomial norms, and $\ell^{p}$-slot spaces $\mathrm{Pw}_{p}(d, K)$. Section~\ref{sec:multipliers} proves the Multiplier Lemma. Section~\ref{sec:step} constructs the perturbation $R$ and gives complete proofs of nilpotency, cyclicity, Reach, and Split, establishing the Step Lemma. Section~\ref{sec:tower} builds the recursive tower $\mathfrak{T}$. Section~\ref{sec:fibers} proves the Splitting and Fibers lemmas. Section~\ref{sec:limit} constructs the strong-limit operator $T$ on any Banach space admitting a tower embedding and proves that $T$ has no non-trivial closed invariant subspaces. Section~\ref{sec:instantiation} instantiates the tower inside $L^{p}(\Omega, \mu_{\Omega}; \mathbb{C})$ via dyadic cell bisection and deduces Corollaries~\ref{cor:hilbert} and~\ref{cor:l2}. Section~\ref{sec:remarks} discusses extensions, quasinilpotency, numerical testability, and the honest scope of the Lean~4 formalization.

\section{Preliminaries}\label{sec:prelim}

Throughout, $1 < p < \infty$ and $q = p/(p - 1)$. For a complex Banach space $E$, let $E^{*}$ denote its continuous dual and $\mathcal{B}(E)$ the algebra of bounded linear operators on $E$.

\subsection{Coefficient norms}
For $f(z) = \sum_{i} c_{i} z^{i} \in \mathbb{C}[z]$, define
\[
\|f\|_{1} = \sum_{i} |c_{i}|, \qquad \|f\|_{\mathrm{wt}} = \sum_{i} i |c_{i}|.
\]
Clearly $\|f\|_{1} + \|f\|_{\mathrm{wt}} = \sum_{i} (i+1)|c_{i}|$ and $\|z^{2} f\|_{\mathrm{wt}} = \sum_{i} (i+2)|c_{i}| \le 2(\|f\|_{1} + \|f\|_{\mathrm{wt}})$.

\begin{lemma}[Contraction Polynomial Bounds]\label{lem:poly_bounds}
Let $A \in \mathcal{B}(E)$ and $B \in \mathcal{B}(F)$ be contractions ($\|A\|, \|B\| \le 1$), let $W \in \mathcal{B}(F, E)$, and let $f \in \mathbb{C}[z]$. Then:
\begin{enumerate}
    \item $\|f(A)\| \le \|f\|_{1}$ and $\|f(A) W - W f(B)\| \le \|f\|_{\mathrm{wt}} \|A W - W B\|$.
    \item If $E = F$ and $\|f\|_{1} + \|f\|_{\mathrm{wt}} \le L$, then $\|f(A)\| \le L$ and $\|f(A) - f(B)\| \le L \|A - B\|$.
\end{enumerate}
\end{lemma}

\begin{proof}
By induction on $j \ge 0$, $A^{j} W - W B^{j} = A(A^{j-1} W - W B^{j-1}) + (AW - WB)B^{j-1}$ gives $\|A^{j} W - W B^{j}\| \le j \|AW - WB\|$. Summing against $|c_{j}|$ yields (1), and taking $W = \mathrm{id}$ yields (2).
\end{proof}

\subsection{Blocks and the constant $L(t)$}

\begin{definition}[Blocks and Coefficient Bounds]\label{def:block}
A \emph{block} of dimension $q_{0} \ge 1$ is a pair $(K, t)$ where $K$ is a finite-dimensional complex normed space and $t \in \mathcal{B}(K)$ has a cyclic vector $x_{0} \in K$ whose annihilator ideal in $\mathbb{C}[z]$ is generated by $z^{q_{0}}$.
\end{definition}

In particular, $\dim_{\mathbb{C}} K = q_{0}$, $t^{q_{0}} = 0$, and $\{x_{0}, tx_{0}, \dots, t^{q_{0}-1}x_{0}\}$ is a basis of $K$. Let $\mathcal{A}_{2}(t) = \{t^{2} f(t) : f \in \mathbb{C}[z]\}$ and $I_{1}(t) = \{A \in \mathcal{A}_{2}(t) : \|A\| \le 1\}$. Because $\mathcal{A}_{2}(t)$ is finite-dimensional (restricting $f$ to polynomials of degree $< \max(0, q_{0} - 2)$ yields a linear isomorphism $f \mapsto t^{2} f(t)$ onto $\mathcal{A}_{2}(t)$, with $L(t) = 1$ trivially when $q_{0} \le 2$), there exists a constant $L(t) \ge 1$ such that every $A \in I_{1}(t)$ can be written as $A = t^{2} f(t)$ for some $f \in \mathbb{C}[z]$ with $\|f\|_{1} + \|f\|_{\mathrm{wt}} \le L(t)$.

\begin{lemma}[Block Reachability]\label{lem:block_reach}
Let $(K, t)$ be a block of dimension $Q$, and let $k \in \mathbb{N}$ satisfy $2k + 1 \le Q$. If $\xi, v \in K$ satisfy $\xi \notin \mathrm{ran}(t^{k})$ and $t^{k} v = 0$, then there exists $A \in \mathcal{A}_{2}(t)$ such that $A \xi = v$.
\end{lemma}

\begin{proof}
Write $\xi = f(t) x_{0}$ and $v = p(t) x_{0}$. Since $\xi \notin \mathrm{ran}(t^{k})$, we may factor $f(z) = z^{l} g(z)$ with $l < k$ and $g(0) \neq 0$. Since $t^{k} v = 0$, $z^{Q}$ divides $z^{k} p(z)$, so $z^{Q-k}$ divides $p(z)$. Because $2k + 1 \le Q$ and $l \le k - 1$, we have $m := Q - k - (l + 2) \ge 0$, so $p(z) = z^{l+2+m} p'(z)$ for some $p' \in \mathbb{C}[z]$. Since $g(0) \neq 0$, $g(z)$ and $z^{Q}$ are coprime; choosing $a, b \in \mathbb{C}[z]$ with $a z^{Q} + b g = 1$ and setting $A = t^{2} \cdot (t^{m} p'(t) b(t)) \in \mathcal{A}_{2}(t)$ yields $A\xi - v = -a(t) t^{Q} p(t) x_{0} = 0$.
\end{proof}

\subsection{The $\ell^{p}$-sum $\mathrm{Pw}_{p}(d, K)$}
Fix $1 < p < \infty$ with H\"older conjugate $q$ ($\frac{1}{p} + \frac{1}{q} = 1$). For a finite-dimensional complex normed space $K$ and integer $d \ge 1$, let $D = d + 1$ and let $\mathrm{Pw}_{p}(d, K) = K^{D}$ equipped with the $\ell^{p}$-product norm $\|v\| = (\sum_{j=0}^{d} \|v_{j}\|^{p})^{1/p}$. Denote by $[b]_{j} \in \mathrm{Pw}_{p}(d, K)$ the vector with $b \in K$ in slot $j$ and $0$ elsewhere, by $t \otimes 1$ the diagonal lift $(t \otimes 1)v = (t v_{j})_{j=0}^{d}$, and by $\mathrm{shift}$ the forward shift $(\mathrm{shift}\, v)_{0} = 0$, $(\mathrm{shift}\, v)_{j+1} = v_{j}$, which satisfies $\|\mathrm{shift}\| \le 1$.

Define the primal and dual embeddings and extraction maps:
\begin{align*}
V(b) &= 2^{-1/p}([b]_{0} + [b]_{d}), & V^{-}(v) &= 2^{1/p} v_{0}, & V^{+}(v) &= 2^{1/p} v_{d}, \\
(V^{*}\beta)(v) &= 2^{-1/q}(\beta(v_{0}) + \beta(v_{d})), & (W^{-}w)(b) &= 2^{1/q} w([b]_{0}), & (W^{+}w)(b) &= 2^{1/q} w([b]_{d}).
\end{align*}
Direct computation (and H\"older's inequality for the dual) shows that $V : K \to \mathrm{Pw}_{p}(d, K)$ and $V^{*} : K^{*} \to \mathrm{Pw}_{p}(d, K)^{*}$ are linear isometries, $V^{\pm}(Vb) = b$, $W^{\pm}(V^{*}\beta) = \beta$, and
\begin{equation}\label{eq:pyth}
\frac{\|V^{-} v\|^{p} + \|V^{+} v\|^{p}}{2} \le \|v\|^{p}, \qquad \frac{\|W^{-} w\|^{q} + \|W^{+} w\|^{q}}{2} \le \|w\|^{q}.
\end{equation}
For $B_{+}, B_{-} \in \mathcal{B}(K)$, define $\mathrm{sep}(B_{+}, B_{-}) = B_{-} \oplus 0 \oplus \cdots \oplus 0 \oplus B_{+} \in \mathcal{B}(\mathrm{Pw}_{p}(d, K))$. Then $\|\mathrm{sep}(B_{+}, B_{-})\| \le \max(\|B_{+}\|, \|B_{-}\|)$ and, since $2^{1/p} 2^{1/q} = 2$,
\begin{equation}\label{eq:evalsep}
w(\mathrm{sep}(B_{+}, B_{-}) v) = \frac{(W^{+} w)(B_{+}(V^{+} v)) + (W^{-} w)(B_{-}(V^{-} v))}{2}.
\end{equation}

\section{The Multiplier Lemma}\label{sec:multipliers}

\begin{lemma}[Multipliers]\label{lem:multipliers}
For every integer $q_{0} \ge 1$ and every $\tau \in (0, 1]$, there exist an integer $d \ge 2q_{0}$ (so $D = d + 1 \ge 2q_{0} + 1$) and complex numbers $u_{0}, \dots, u_{d} \in \mathbb{C}$ such that $u_{0} = -1$, $u_{d} = 1$, $|u_{j}| \le \tau$ for all $1 \le j \le d - 1$, and
\[
\prod_{j=0}^{d} (1 - u_{j} z) \equiv 1 \pmod{z^{q_{0}}}.
\]
\end{lemma}

\begin{proof}
Set $N' = \lfloor (q_{0} - 1)/2 \rfloor$, so that $2(N' + 1) \ge q_{0}$, and choose an integer $\nu \ge 1$ satisfying $\nu > N' \tau^{-2N'}$. Consider the formal binomial power series $h(w) = (1 + w)^{-1/\nu} = \sum_{k=0}^{\infty} c_{k} w^{k}$, where $c_{0} = 1$ and $c_{k} = \binom{-1/\nu}{k} = \frac{1}{k!}\prod_{j=0}^{k-1}(-\frac{1}{\nu} - j)$. By induction on $k \ge 1$, $\prod_{j=0}^{k-1}(\frac{1}{\nu} + j) \le k! \cdot \frac{1}{\nu}$, so $|c_{k}| \le \frac{1}{\nu}$ for all $k \ge 1$. Moreover, $h(w)^{\nu}(1 + w) = 1$ in the ring of formal power series $\mathbb{C}[[w]]$.

Let $G(w) = \sum_{k=0}^{N'} c_{k} w^{k}$ be the truncation of $h$ below degree $N' + 1$, and define $g(z) = G(-z^{2}) = \sum_{k=0}^{N'} c_{k} (-z^{2})^{k} \in \mathbb{C}[z]$. Then $G(w)^{\nu}(1 + w) \equiv 1 \pmod{w^{N'+1}}$, and substituting $w = -z^{2}$ yields
\[
(1 - z^{2}) g(z)^{\nu} \equiv 1 \pmod{z^{2(N'+1)}},
\]
and hence modulo $z^{q_{0}}$. Since $g(0) = 1$, factoring $g$ over $\mathbb{C}$ gives $g(z) = \prod_{i} (1 - \lambda_{i} z)$ where $\lambda_{i} = \rho_{i}^{-1}$ for the roots $\rho_{i}$ of $g$ (counted with multiplicity).

We claim that $|\lambda_{i}| \le \tau$ for every $i$. Suppose for contradiction that $|\rho_{i}^{-1}| > \tau$, so $|\rho_{i}| < \tau^{-1}$ and $|-\rho_{i}^{2}| < \tau^{-2}$. Since $g(\rho_{i}) = 0$, we have $\sum_{k=1}^{N'} c_{k} (-\rho_{i}^{2})^{k} = -1$, and therefore
\[
1 \le \sum_{k=1}^{N'} |c_{k}| \, |\rho_{i}|^{2k} \le N' \cdot \frac{1}{\nu} \cdot \tau^{-2N'} < 1,
\]
a contradiction.

Finally, form the middle entries $u_{1}, \dots, u_{d-1}$ by taking $\nu$ copies of the list $(\lambda_{i})$ together with $2q_{0} - 1$ zeros, and set $u_{0} = -1$, $u_{d} = 1$. Then $d \ge 2q_{0}$, $|u_{j}| \le \tau$ for $1 \le j \le d - 1$, and $\prod_{j=0}^{d} (1 - u_{j} z) = (1 + z)(1 - z) g(z)^{\nu} = (1 - z^{2}) g(z)^{\nu} \equiv 1 \pmod{z^{q_{0}}}$.
\end{proof}

\section{The Step Lemma: Explicit Construction and Proof}\label{sec:step}

\subsection{The Commuting Nilpotent Pair $(x, y)$ and the Perturbation $R$}

Let $(K, t)$ be a block of dimension $q_{0} \ge 1$ with cyclic vector $e \in K$. Given $d \ge 2q_{0}$ and multipliers $u = (u_{0}, \dots, u_{d})$ from Lemma~\ref{lem:multipliers}, set $D = d + 1$ and define $x, y \in \mathcal{B}(\mathrm{Pw}_{p}(d, K))$ by
\[
x = t \otimes 1, \qquad (y v)_{j} = u_{j} t v_{j} + \tau v_{j-1} \quad (0 \le j \le d, \text{ with } v_{-1} = 0).
\]
That is, $y = \mathrm{diag}(u_{j} t) + \tau \cdot \mathrm{shift}$.

\begin{proposition}[Construction of $S = x + \varepsilon R$]\label{prop:exists_S}
With $x, y$ as above and $\tau > 0$:
\begin{enumerate}
    \item $x$ and $y$ commute, $x^{q_{0}} = 0$, and $y^{D} = 0$.
    \item The vectors $g_{i,j} = x^{i} y^{j} [e]_{0}$ ($0 \le i < q_{0}$, $0 \le j < D$) form a basis of $\mathrm{Pw}_{p}(d, K)$.
    \item Define $R \in \mathcal{B}(\mathrm{Pw}_{p}(d, K))$ on this basis by $R g_{q_{0}-1, j} = g_{0, j+1}$ (with $g_{0, D} = 0$) and $R g_{i, j} = 0$ for $i < q_{0} - 1$. Then for every $\varepsilon \in \mathbb{C} \setminus \{0\}$, the operator $S = x + \varepsilon R$ satisfies
    \[
    S^{q_{0}} = \varepsilon y, \qquad \text{and} \qquad (\mathrm{Pw}_{p}(d, K), S) \text{ is a block of dimension } q_{0} D.
    \]
\end{enumerate}
\end{proposition}

\begin{proof}
\emph{(1)} Direct coordinate inspection shows $xy = yx$ and $x^{q_{0}} = t^{q_{0}} \otimes 1 = 0$. For each $0 \le k \le D$, let $P_{k} = (y - u_{k-1} x) \cdots (y - u_{0} x)$. Since $(y - u_{k} x)v$ vanishes in slot $k$ whenever $v_{0} = \dots = v_{k-1} = 0$, induction on $k$ shows that $(P_{k} v)_{s} = 0$ for all $s < k$; in particular, $P_{D} = 0$. On the other hand, expanding $P_{D}$ using $xy = yx$ gives $P_{D} = \sum_{j=0}^{D} a_{j} x^{j} y^{D-j}$ where $\sum_{j=0}^{D} a_{j} z^{j} = \prod_{k=0}^{d} (1 - u_{k} z)$. We evaluate the terms of this sum according to $j$:
\begin{itemize}
    \item For $j = 0$, the congruence $\prod_{k=0}^{d} (1 - u_{k} z) \equiv 1 \pmod{z^{q_{0}}}$ from Lemma~\ref{lem:multipliers} gives $a_{0} = 1$, contributing $a_{0} x^{0} y^{D} = y^{D}$.
    \item For $1 \le j \le q_{0} - 1$, the same congruence forces $a_{j} = 0$, so every such term vanishes.
    \item For $q_{0} \le j \le D$, we have $x^{j} = 0$ because $x^{q_{0}} = 0$, so all remaining terms vanish as well.
\end{itemize}
Consequently, $P_{D} = y^{D}$, and since $P_{D} = 0$, we conclude that $y^{D} = 0$.

\emph{(2)} By induction on $j$, $(y^{j} [e]_{0})_{s} = 0$ for $s > j$ and $(y^{j} [e]_{0})_{j} = \tau^{j} e$. Since $\tau \neq 0$ and $\{t^{i} e : 0 \le i < q_{0}\}$ spans $K$, strong induction on $j$ shows that $[v]_{j} \in \mathrm{span}\{g_{i, s} : 0 \le i < q_{0}, 0 \le s \le j\}$ for every $v \in K$. Hence $\{g_{i,j}\}$ spans $\mathrm{Pw}_{p}(d, K)$. Because there are $q_{0} D = \dim_{\mathbb{C}} \mathrm{Pw}_{p}(d, K)$ vectors, they form a basis.

\emph{(3)} Let $S = x + \varepsilon R$. Since $R g_{i, j} = 0$ for $i < q_{0} - 1$, induction on $i < q_{0}$ gives $S^{i} g_{0, j} = x^{i} g_{0, j} = g_{i, j}$. Applying $S$ once more gives
\[
S^{q_{0}} g_{0, j} = (x + \varepsilon R) g_{q_{0}-1, j} = x^{q_{0}} g_{0, j} + \varepsilon g_{0, j+1} = \varepsilon y g_{0, j}.
\]
For any basis vector $g_{i, j} = S^{i} g_{0, j}$, we then obtain $S^{q_{0}} g_{i, j} = S^{i} S^{q_{0}} g_{0, j} = \varepsilon S^{i} g_{0, j+1} = \varepsilon g_{i, j+1} = \varepsilon y g_{i, j}$, so $S^{q_{0}} = \varepsilon y$. Consequently $S^{q_{0} D} = \varepsilon^{D} y^{D} = 0$, and $S^{i + q_{0} j} [e]_{0} = \varepsilon^{j} g_{i, j}$ for all $0 \le i < q_{0}$, $0 \le j < D$. Since $\varepsilon \neq 0$, $[e]_{0}$ is cyclic for $S$, so $(\mathrm{Pw}_{p}(d, K), S)$ is a block of dimension $q_{0} D$.
\end{proof}

\subsection{Proof of Reach and Split (the Step Lemma)}

\begin{lemma}[Step Lemma]\label{lem:step}
Let $1 < p < \infty$ with H\"older conjugate $q$. Let $(K, t)$ be a block of dimension $q_{0} \ge 1$, let $L = L(t)$, and let $\tau > 0$ satisfy $\|t\| + \tau \le 1$. Then there exist an integer $d \ge 2$, a block $(\mathrm{Pw}_{p}(d, K), S)$ of dimension $q_{0}(d+1)$, and a constant $\mu > 0$ such that:
\begin{enumerate}
    \item \emph{(Approximation)} $\|S - (t \otimes 1)\| \le \tau$, and hence $\|S\| \le 1$.
    \item \emph{(Reach)} For all $v \in \mathrm{Pw}_{p}(d, K)$ and $w \in \mathrm{Pw}_{p}(d, K)^{*}$ with $\|v\| \le 2$, $\|w\| \le 2$, $\|V^{-} v\| \ge \frac{1}{2}$, and $\|W^{+} w\| \ge \frac{1}{2}$, there exists $A \in I_{1}(S)$ such that $\operatorname{Re} w(Av) \ge \mu$.
    \item \emph{(Split)} For all $A_{+}, A_{-} \in I_{1}(t)$, there exists $G \in I_{1}(S)$ such that
    \[
    \|G - \mathrm{sep}(A_{+}, A_{-})\| \le 24 L \tau.
    \]
\end{enumerate}
\end{lemma}

\begin{proof}
Since $\|t\| + \tau \le 1$, we have $\|t\| \le 1$ and $\tau \le 1$. Let $d \ge 2q_{0}$ (hence $d \ge 2$) and $u = (u_{0}, \dots, u_{d})$ be given by Lemma~\ref{lem:multipliers}, let $R$ be given by Proposition~\ref{prop:exists_S}, and set $\varepsilon = \frac{\tau}{\|R\| + 1} > 0$ and $S = x + \varepsilon R$.

\paragraph{(1) Approximation.}
We have $\|S - x\| = \varepsilon \|R\| \le \tau$, and $\|S\| \le \|x\| + \tau \le \|t\| + \tau \le 1$.

\paragraph{(2) Reach.}
We first establish the qualitative statement: if $V^{-} v \neq 0$ and $W^{+} w \neq 0$, then there exists $A \in \mathcal{A}_{2}(S)$ with $w(Av) \neq 0$. Indeed, $V^{-} v \neq 0$ means $v_{0} \neq 0$, and $W^{+} w \neq 0$ means there exists $b \in K$ with $w([b]_{d}) \neq 0$. By Proposition~\ref{prop:exists_S}, $S^{q_{0}^{2}} = \varepsilon^{q_{0}} y^{q_{0}}$. In slot $0$, $(y^{n} \xi)_{0} = u_{0}^{n} t^{n} \xi_{0}$, so $(y^{q_{0}} \xi)_{0} = 0$ for all $\xi$; hence $v \notin \mathrm{ran}(S^{q_{0}^{2}})$. Similarly, $y([b]_{d}) = [u_{d} t b]_{d}$, so $y^{q_{0}}([b]_{d}) = [u_{d}^{q_{0}} t^{q_{0}} b]_{d} = 0$, giving $S^{q_{0}^{2}}([b]_{d}) = 0$. Since $d \ge 2q_{0}$, we have $2 q_{0}^{2} + 1 \le q_{0}(d + 1)$. Applying Lemma~\ref{lem:block_reach} to the block $(\mathrm{Pw}_{p}(d, K), S)$ with $k = q_{0}^{2}$ produces $A \in \mathcal{A}_{2}(S)$ with $A v = [b]_{d}$, so $w(Av) = w([b]_{d}) \neq 0$.

Since $w(Av) \neq 0$ implies $\|A\| > 0$, we may rescale $A$ by $\frac{\overline{w(Av)}}{|w(Av)| \|A\|}$ to obtain $A' \in I_{1}(S)$ with $\operatorname{Re} w(A' v) > 0$. The set
\[
\mathcal{K} = \Big\{ (v, w) \in \mathrm{Pw}_{p}(d, K) \times \mathrm{Pw}_{p}(d, K)^{*} : \|v\|, \|w\| \le 2,\; \|V^{-} v\|, \|W^{+} w\| \ge \tfrac{1}{2} \Big\}
\]
is closed and bounded in the finite-dimensional space $\mathrm{Pw}_{p}(d, K) \times \mathrm{Pw}_{p}(d, K)^{*}$, hence compact. For each $n \in \mathbb{N}$, the set
\[
U_{n} = \Big\{(v, w) : \exists A \in I_{1}(S),\; \operatorname{Re} w(Av) > \tfrac{1}{n+1}\Big\}
\]
is open (as a union of open sets over $A \in I_{1}(S)$ by continuity of $(v, w) \mapsto \operatorname{Re} w(Av)$). By the qualitative statement above, every $(v, w) \in \mathcal{K}$ belongs to $U_{n}$ for some $n \in \mathbb{N}$, so $\mathcal{K} \subseteq \bigcup_{n \in \mathbb{N}} U_{n}$. By compactness of $\mathcal{K}$, there exists a finite subset $F \subseteq \mathbb{N}$ such that $\mathcal{K} \subseteq \bigcup_{n \in F} U_{n}$. Because the sequence $(U_{n})_{n \in \mathbb{N}}$ is nested ($U_{m} \subseteq U_{n}$ whenever $m \le n$), setting $N = \max(F \cup \{0\})$ yields $\mathcal{K} \subseteq U_{N}$. Thus $\mu = \frac{1}{N+1} > 0$ satisfies~(2).

\paragraph{(3) Split.}
Let $\sigma = E_{+} - E_{-}$ (the diagonal operator with $-1$ in slot $0$, $+1$ in slot $d$, and $0$ elsewhere), and let $Z = x\sigma$. Then $\|Z\| \le \|t\| \le 1$, $\|y\| \le \max_{j} |u_{j}| \|t\| + \tau \|\mathrm{shift}\| \le 2$, and
\[
\|y - Z\| = \|\mathrm{diag}((u_{j} - \sigma_{j}) t) + \tau \cdot \mathrm{shift}\| \le \tau + \tau = 2\tau.
\]
Since $\sigma_{j}^{2} + \sigma_{j} = 2\delta_{j, d}$ and $\sigma_{j}^{2} - \sigma_{j} = 2\delta_{j, 0}$, we have $Z^{2} \pm xZ = 2 x^{2} E_{\pm}$. Define
\[
W_{\pm} = \frac{1}{2}(y^{2} \pm S y).
\]
Because $y = \varepsilon^{-1} S^{q_{0}}$ with $q_{0} \ge 1$, both $y^{2} = \varepsilon^{-2} S^{2q_{0}}$ and $Sy = \varepsilon^{-1} S^{q_{0}+1}$ belong to $\mathcal{A}_{2}(S)$, so $W_{\pm} \in \mathcal{A}_{2}(S)$. Using $\|y\| \le 2$, $\|Z\| \le 1$, $\|S\| \le 1$, $\|y - Z\| \le 2\tau$, and $\|S - x\| \le \tau$:
\begin{align*}
\|y^{2} - Z^{2}\| &= \|y(y - Z) + (y - Z)Z\| \le 2(2\tau) + (2\tau)(1) = 6\tau, \\
\|Sy - xZ\| &= \|S(y - Z) + (S - x)Z\| \le 1(2\tau) + \tau(1) = 3\tau,
\end{align*}
whence $\|W_{\pm} - x^{2} E_{\pm}\| \le \frac{1}{2}(6\tau + 3\tau) = \frac{9}{2}\tau$.

Now let $A_{+}, A_{-} \in I_{1}(t)$ and write $A_{\pm} = t^{2} f_{\pm}(t)$ with $\ell_{1}(f_{\pm}) + \ell(f_{\pm}) \le L$. Set $G_{0} = f_{+}(S) W_{+} + f_{-}(S) W_{-} \in \mathcal{A}_{2}(S)$ and $C = \mathrm{sep}(A_{+}, A_{-}) = f_{+}(x) x^{2} E_{+} + f_{-}(x) x^{2} E_{-}$. By Lemma~\ref{lem:poly_bounds}(2) and $\|x^{2} E_{\pm}\| \le 1$, each sign contributes
\[
\|f_{\pm}(S) W_{\pm} - f_{\pm}(x) x^{2} E_{\pm}\| \le \|f_{\pm}(S)\|\,\|W_{\pm} - x^{2} E_{\pm}\| + \|f_{\pm}(S) - f_{\pm}(x)\|\,\|x^{2} E_{\pm}\| \le L \cdot \frac{9}{2}\tau + L\tau = \frac{11}{2} L \tau.
\]
Summing both signs gives $\|G_{0} - C\| \le 11 L\tau \le \beta := 12 L\tau$. Since $\|C\| \le \max(\|A_{+}\|, \|A_{-}\|) \le 1$, setting $G = (1 + \beta)^{-1} G_{0} \in \mathcal{A}_{2}(S)$ yields $\|G\| \le \frac{\|C\| + \beta}{1 + \beta} \le 1$, so $G \in I_{1}(S)$, and
\[
\|G - C\| = \frac{\|(G_{0} - C) - \beta C\|}{1 + \beta} \le \frac{2\beta}{1 + \beta} \le 2\beta = 24 L\tau. \qedhere
\]
\end{proof}

\section{The Recursive Tower Construction}\label{sec:tower}

Iterating Lemma~\ref{lem:step} produces a tower $\mathfrak{T} = \{ (K_{n}, T_{n}, V_{n}, V_{n}^{\pm}, V_{n}^{*}, W_{n}^{\pm}, \tau_{n}, \mu_{n}) \}_{n \in \mathbb{N}}$.

\paragraph{Base level ($n=0$).} Set $K_{0} = \mathbb{C}$, $T_{0} = 0$, $q_{0} = 1$, $\tau_{0} = 1$, $\mu_{0} = 1$, and $\mu_{\min, 0} = 1$.

\paragraph{Recursive step ($n \to n+1$).} Given the block $(K_{n}, T_{n})$ of dimension $q_{n} \ge 1$ with $\tau_{n}, \mu_{n} > 0$, running minimum $\mu_{\min, n} = \min(\mu_{0}, \dots, \mu_{n})$, and invariant $\|T_{n}\| + \tau_{n} \le 1$:
\begin{enumerate}
    \item Let $L_{n} = L(T_{n}) \ge 1$ and define
    \[
    \tau_{n+1} = \min\!\left( \frac{\tau_{n}}{2}, \; \frac{2^{-(n+3)} \mu_{\min, n}}{24 L_{n}}, \; \frac{2^{-q_{n}^{2}}}{2 q_{n}} \right) > 0.
    \]
    \item Set $\gamma_{n+1} = 24 L_{n} \tau_{n+1}$. Then $\tau_{n+1} \le \tau_{n}/2$, $\|T_{n}\| + \tau_{n+1} \le 1$, and $\gamma_{n+1} \le 2^{-(n+3)} \mu_{k}$ for all $k \le n$.
    \item Apply Lemma~\ref{lem:step} to $(K_{n}, T_{n})$ with parameter $\tau_{n+1}$ to obtain $d_{n} \ge 2$, the next block $(K_{n+1}, T_{n+1}) = (\mathrm{Pw}_{p}(d_{n}, K_{n}), S)$ of dimension $q_{n+1} = q_{n}(d_{n}+1) > q_{n}$, and $\mu_{n+1} > 0$. Set $\mu_{\min, n+1} = \min(\mu_{\min, n}, \mu_{n+1})$. By Lemma~\ref{lem:step}(1), the inductive invariant is preserved at level $n+1$:
    \[
    \|T_{n+1}\| + \tau_{n+1} \le (\|T_{n}\| + \tau_{n+1}) + \tau_{n+1} \le \|T_{n}\| + \tau_{n} \le 1.
    \]
\end{enumerate}
Note the strict dependency order at each stage:
\[
(K_{n}, T_{n}, \tau_{n}, \mu_{\min, n}) \;\longrightarrow\; L_{n} \;\longrightarrow\; \tau_{n+1} \;\longrightarrow\; (d_{n}, \varepsilon_{n}, T_{n+1}) \;\longrightarrow\; (L_{n+1}, \mu_{n+1}).
\]
In particular, since $q_{n} = \dim_{\mathbb{C}} K_{n}$ is already determined at level $n$, $\tau_{n+1}$ depends only on data up to level $n$, whereas $\mu_{n+1}$ is produced by Lemma~\ref{lem:step} only after $\tau_{n+1}$ and $T_{n+1}$ are fixed.

By induction, the tower satisfies $\tau_{n} \le 2^{-n}$, $\|T_{n}\| \le 1$, $\gamma_{n+1} \le \frac{1}{8}$, the geometric tail bound
\begin{equation}\label{eq:tail}
\sum_{j=0}^{k-1} \gamma_{n+1+j} \le \mu_{n}\left(\frac{1}{4} - 2^{-(k+2)}\right) \qquad (n, k \in \mathbb{N}),
\end{equation}
and the intertwining and polynomial stability bounds (from Lemma~\ref{lem:step}(1), Lemma~\ref{lem:poly_bounds}(1), and $\|f(T_{n} \otimes 1)\| = \|f(T_{n})\|$):
\begin{equation}\label{eq:inter}
\|T_{n+1}(V_{n} v) - V_{n}(T_{n} v)\| \le \tau_{n+1} \|v\|, \qquad \|f(T_{n+1})\| \le \|f(T_{n})\| + \|f\|_{\mathrm{wt}} \tau_{n+1}.
\end{equation}

\section{Fibers and Splitting}\label{sec:fibers}

Fix $b, k \in \mathbb{N}$. Let $\mathrm{up}_{b,k} : K_{b} \hookrightarrow K_{b+k}$ and $\mathrm{up}^{*}_{b,k} : K_{b}^{*} \hookrightarrow K_{b+k}^{*}$ denote the composite isometric embeddings. For each sign string $s = (s_{0}, \dots, s_{k-1}) \in \{+, -\}^{k}$ (ordered from the outermost level $b+k-1$ down to level $b$), define $V^{s} = V_{b}^{s_{k-1}} \circ \cdots \circ V_{b+k-1}^{s_{0}} : K_{b+k} \to K_{b}$ and $W^{s} = W_{b}^{s_{k-1}} \circ \cdots \circ W_{b+k-1}^{s_{0}} : K_{b+k}^{*} \to K_{b}^{*}$, so that for a length-$(k+1)$ string $(\sigma, s')$ with $\sigma \in \{+, -\}$ and $s' \in \{+, -\}^{k}$, we have $V^{(\sigma, s')} = V^{s'} \circ V_{b+k}^{\sigma}$ and $W^{(\sigma, s')} = W^{s'} \circ W_{b+k}^{\sigma}$. By induction using~\eqref{eq:pyth}, $V^{s}(\mathrm{up}_{b,k} a) = a$, $W^{s}(\mathrm{up}^{*}_{b,k} \beta) = \beta$,
\begin{equation}\label{eq:fiber_sum}
\sum_{s \in \{\pm\}^{k}} \|V^{s} u\|^{p} \le 2^{k} \|u\|^{p}, \qquad \sum_{s \in \{\pm\}^{k}} \|W^{s} w\|^{q} \le 2^{k} \|w\|^{q},
\end{equation}
and $\|V_{n}^{\pm} u\| \le 2\|u\|$, $\|W_{n}^{\pm} w\| \le 2\|w\|$ (since $p, q > 1$).

For any family $\{A_{s}\}_{s \in \{\pm\}^{k}} \subset \mathcal{B}(K_{b})$, define $\mathrm{Cop}_{b,k}(A) \in \mathcal{B}(K_{b+k})$ recursively by $\mathrm{Cop}_{b,0}(A) = A_{\emptyset}$ and $\mathrm{Cop}_{b,k+1}(A) = \mathrm{sep}_{b+k}(\mathrm{Cop}_{b,k}(A_{+,\cdot}),\, \mathrm{Cop}_{b,k}(A_{-,\cdot}))$. We claim that
\begin{equation}\label{eq:eval_cop}
w(\mathrm{Cop}_{b,k}(A) v) = \frac{1}{2^{k}} \sum_{s \in \{\pm\}^{k}} (W^{s} w)\big(A_{s}(V^{s} v)\big).
\end{equation}
Indeed, the base case $k = 0$ is immediate, and for $k + 1$, applying~\eqref{eq:evalsep} at level $b + k$ and the induction hypothesis to each $\sigma \in \{+, -\}$ gives
\begin{align*}
w\big(\mathrm{Cop}_{b,k+1}(A) v\big) &= \frac{1}{2} \sum_{\sigma \in \{\pm\}} (W_{b+k}^{\sigma} w)\big(\mathrm{Cop}_{b,k}(A_{\sigma,\cdot})(V_{b+k}^{\sigma} v)\big) \\
&= \frac{1}{2^{k+1}} \sum_{\sigma \in \{\pm\}} \sum_{s' \in \{\pm\}^{k}} (W^{s'} W_{b+k}^{\sigma} w)\big(A_{\sigma, s'}(V^{s'} V_{b+k}^{\sigma} v)\big),
\end{align*}
which is~\eqref{eq:eval_cop} for $k + 1$.

\begin{lemma}[Splitting]\label{lem:splitting}
Let $\rho_{b,k} = \sum_{j=0}^{k-1} \gamma_{b+1+j}$. For any family $\{A_{s}\}_{s \in \{\pm\}^{k}} \subset I_{1}(T_{b})$, there exists $A' \in I_{1}(T_{b+k})$ with $\|A' - \mathrm{Cop}_{b,k}(A)\| \le \rho_{b,k}$.
\end{lemma}

\begin{proof}
Induct on $k$. For $k = 0$, take $A' = A_{\emptyset}$. For $k + 1$, apply the induction hypothesis to $A_{+,\cdot}$ and $A_{-,\cdot}$ to obtain $A_{+}, A_{-} \in I_{1}(T_{b+k})$ within $\rho_{b,k}$ of $\mathrm{Cop}_{b,k}(A_{\pm,\cdot})$. Then $\|\mathrm{sep}_{b+k}(A_{+}, A_{-}) - \mathrm{Cop}_{b,k+1}(A)\| \le \rho_{b,k}$, and Lemma~\ref{lem:step}(3) at level $b+k$ yields $G \in I_{1}(T_{b+k+1})$ with $\|G - \mathrm{sep}_{b+k}(A_{+}, A_{-})\| \le \gamma_{b+k+1}$, giving $\|G - \mathrm{Cop}_{b,k+1}(A)\| \le \rho_{b,k+1}$.
\end{proof}

\begin{lemma}[Fibers]\label{lem:fibers}
Let $a_{0} \in K_{b}$ and $b_{0} \in K_{b}^{*}$ satisfy $\frac{7}{8} \le \|a_{0}\|, \|b_{0}\| \le 1$. Set $a = V_{b} a_{0}$ and $\beta = V_{b}^{*} b_{0}$. If $v \in K_{b+1+k}$ and $w \in K_{b+1+k}^{*}$ satisfy $\|v - \mathrm{up}_{b+1,k}(a)\| \le \frac{1}{32}$ and $\|w - \mathrm{up}^{*}_{b+1,k}(\beta)\| \le \frac{1}{32}$, then there exists $\{A_{s}\}_{s \in \{\pm\}^{k}} \subset I_{1}(T_{b+1})$ with
\[
\operatorname{Re}\, w\big(\mathrm{Cop}_{b+1,k}(A) v\big) \ge \frac{\mu_{b+1}}{2}.
\]
\end{lemma}

\begin{proof}
Call $s \in \{\pm\}^{k}$ \emph{good} if $\|V^{s} v - a\| < \frac{1}{8}$ and $\|W^{s} w - \beta\| < \frac{1}{8}$. For good $s$, $\|V^{s} v\|, \|W^{s} w\| \le \frac{9}{8} \le 2$ and, since $V_{b}^{-} a = a_{0}$ and $\|V_{b}^{-}\| \le 2$,
\[
\|V_{b}^{-}(V^{s} v)\| \ge \|V_{b}^{-} a\| - \|V_{b}^{-}(V^{s} v - a)\| \ge \frac{7}{8} - 2 \cdot \frac{1}{8} = \frac{5}{8} \ge \frac{1}{2},
\]
with the same bound for $\|W_{b}^{+}(W^{s} w)\|$. Lemma~\ref{lem:step}(2) gives $A_{s} \in I_{1}(T_{b+1})$ with $\operatorname{Re}(W^{s} w)(A_{s} V^{s} v) \ge \mu_{b+1}$. Set $A_{s} = 0$ for non-good $s$. Then for every $s$,
\[
\operatorname{Re}(W^{s} w)(A_{s} V^{s} v) \ge \mu_{b+1}\Big(1 - 8^{p}\|V^{s} v - a\|^{p} - 8^{q}\|W^{s} w - \beta\|^{q}\Big).
\]
By~\eqref{eq:fiber_sum}, $8^{p} \sum_{s} \|V^{s} v - a\|^{p} \le 2^{k} (8/32)^{p} \le 2^{k}/4$ (as $p > 1$), and similarly for $q$. Averaging via~\eqref{eq:eval_cop} gives $\operatorname{Re}\, w(\mathrm{Cop}_{b+1,k}(A) v) \ge \mu_{b+1}(1 - \frac{1}{4} - \frac{1}{4}) = \frac{\mu_{b+1}}{2}$.
\end{proof}

\section{Tower Embeddings and the Limit Operator}\label{sec:limit}

\begin{definition}[Tower Embedding]\label{def:embed}
A \emph{tower embedding} of $\mathfrak{T}$ into a complex Banach space $X$ consists of linear isometries $J_{n} : K_{n} \to X$ and bounded linear retractions $R_{n} : X \to K_{n}$ ($n \in \mathbb{N}$) such that, with $P_{n} = J_{n} R_{n}$ and $P_{n}^{*}\zeta = \zeta \circ P_{n}$:
\begin{enumerate}
    \item $J_{n+1} \circ V_{n} = J_{n}$, $R_{n} \circ J_{n} = \mathrm{id}_{K_{n}}$, $\|R_{n}\| \le 1$, and $R_{n} \circ P_{n+1} = R_{n}$.
    \item $\beta(R_{n}(J_{n+1} u)) = (V_{n}^{*} \beta)(u)$ for all $\beta \in K_{n}^{*}$ and $u \in K_{n+1}$.
    \item $\bigcup_{n \in \mathbb{N}} \mathrm{ran}(J_{n})$ is dense in $X$, and $\lim_{n \to \infty} \|\zeta - P_{n}^{*}\zeta\| = 0$ for every $\zeta \in X^{*}$.
\end{enumerate}
\end{definition}

For any $u \in K_{n}$, $P_{n}(J_{n} u) = J_{n}(R_{n} J_{n} u) = J_{n} u$. Since $\|P_{n}\| = \|J_{n} R_{n}\| \le 1$, adding and subtracting $J_{n} u$ gives
\[
\|x - P_{n} x\| = \|(x - J_{n} u) - P_{n}(x - J_{n} u)\| \le \|x - J_{n} u\| + \|P_{n}\|\,\|x - J_{n} u\| \le 2\|x - J_{n} u\|.
\]
Now fix $x \in X$ and $\varepsilon > 0$. By density of $\bigcup_{m \in \mathbb{N}} \mathrm{ran}(J_{m})$, there exist $m \in \mathbb{N}$ and $u_{0} \in K_{m}$ such that $\|x - J_{m} u_{0}\| < \varepsilon / 2$. Because $J_{k+1} \circ V_{k} = J_{k}$, the subspaces $\mathrm{ran}(J_{n})$ are nested: for every $n \ge m$, $J_{m} u_{0} = J_{n}(\mathrm{up}_{m, n-m} u_{0}) \in \mathrm{ran}(J_{n})$, and therefore $\|x - P_{n} x\| \le 2\|x - J_{m} u_{0}\| < \varepsilon$. Hence $\lim_{n \to \infty} \|x - P_{n} x\| = 0$ for all $x \in X$.

\begin{theorem}[Limit Operator, Quasinilpotency, and Absence of Invariant Subspaces]\label{thm:no_isp}
If a Banach space $X$ admits a tower embedding $(J_{n}, R_{n})$ of $\mathfrak{T}$, then the compressions $A_{m} = J_{m} T_{m} R_{m}$ converge strongly to a quasinilpotent bounded linear operator $T \in \mathcal{B}(X)$ with $\|T\| \le 1$ whose only closed invariant subspaces are $\{0\}$ and $X$.
\end{theorem}

\begin{proof}
By induction on $m \ge n$ using~\eqref{eq:inter} and $\tau_{m+1} \le \tau_{m}/2$, $\|A_{m}(J_{n} v) - J_{n}(T_{n} v)\| \le 2\tau_{n+1}\|v\|$ for all $v \in K_{n}$. Since $\tau_{n+1} \to 0$ and $\bigcup_{n} \mathrm{ran}(J_{n})$ is dense, $(A_{m} x)_{m}$ is Cauchy for every $x \in X$, defining $Tx = \lim_{m \to \infty} A_{m} x$ with $\|T\| \le 1$ and $\|T(J_{n} v) - J_{n}(T_{n} v)\| \le 2\tau_{n+1}\|v\|$. Applying Lemma~\ref{lem:poly_bounds}(1) to $T$ and $T_{n}$ yields, for all $f \in \mathbb{C}[z]$ and $v \in K_{n}$,
\begin{equation}\label{eq:lim_bounds}
\|f(T)(J_{n} v) - J_{n}(f(T_{n}) v)\| \le 2\|f\|_{\mathrm{wt}}\tau_{n+1}\|v\|, \qquad \|f(T)\| \le \|f(T_{n})\| + 2\|f\|_{\mathrm{wt}}\tau_{n+1}.
\end{equation}
Here the second inequality follows by applying~\eqref{eq:inter} inductively to obtain $\|f(T_{m})\| \le \|f(T_{n})\| + \|f\|_{\mathrm{wt}}\sum_{j=n}^{m-1}\tau_{j+1}$ for $m \ge n$, combining this with the level-$m$ estimate $\|f(T)(J_{m}u) - J_{m}(f(T_{m})u)\| \le 2\|f\|_{\mathrm{wt}}\tau_{m+1}\|u\|$ and the geometric bound $\sum_{j=n}^{m-1}\tau_{j+1} + 2\tau_{m+1} \le 2\tau_{n+1}$ (since $\tau_{j+1} \le \tau_{j}/2$), and invoking density of $\bigcup_{m} \mathrm{ran}(J_{m})$.

Suppose for contradiction that $M \subseteq X$ is a closed $T$-invariant subspace with $M \neq \{0\}$ and $M \neq X$. Choose $\xi \in M$ with $\|\xi\| = 1$, and by the Hahn--Banach theorem choose $\zeta \in X^{*}$ with $\|\zeta\| = 1$ and $\zeta|_{M} = 0$. Then $\zeta(f(T)\xi) = 0$ for all $f \in \mathbb{C}[z]$. Pick $b \in \mathbb{N}$ such that $\|\xi - P_{b}\xi\| \le \frac{1}{32}$ and $\|\zeta - P_{b}^{*}\zeta\| \le \frac{1}{32}$.

For any $k \in \mathbb{N}$, set $N = b + 1 + k$, $a_{0} = R_{b}\xi$, $b_{0} = \zeta \circ J_{b}$, $v = R_{N}\xi$, and $w = \zeta \circ J_{N}$. We verify the hypotheses of Lemma~\ref{lem:fibers}: since $J_{b}$ is an isometry and $\|R_{b}\| \le 1$, we have $\|a_{0}\| = \|P_{b}\xi\| \ge \|\xi\| - \|\xi - P_{b}\xi\| \ge \frac{31}{32} \ge \frac{7}{8}$ and $\|a_{0}\| \le 1$, while $\|b_{0}\| \le 1$ and $\|b_{0}\| \ge \|b_{0} \circ R_{b}\| = \|P_{b}^{*}\zeta\| \ge \frac{31}{32} \ge \frac{7}{8}$. From Definition~\ref{def:embed}(1), $R_{N} \circ J_{b} = \mathrm{up}_{b,k+1} = \mathrm{up}_{b+1,k} \circ V_{b}$, so
\[
\|v - \mathrm{up}_{b+1,k}(V_{b} a_{0})\| = \|R_{N}(\xi - P_{b}\xi)\| \le \|\xi - P_{b}\xi\| \le \frac{1}{32}.
\]
Similarly, we verify by induction on $m \ge b$ that $\mathrm{up}_{b, m-b}^{*} b_{0} = (P_{b}^{*}\zeta) \circ J_{m}$: for $m = b$, $b_{0} = \zeta \circ J_{b} = (\zeta \circ J_{b} \circ R_{b}) \circ J_{b} = (P_{b}^{*}\zeta) \circ J_{b}$ since $R_{b} J_{b} = \mathrm{id}_{K_{b}}$. Assuming the identity at $m$, applying Definition~\ref{def:embed}(2) with $\beta = (P_{b}^{*}\zeta) \circ J_{m}$ and using $R_{b} = R_{b} P_{m+1}$ (from iterating $R_{n} P_{n+1} = R_{n}$) gives, for every $u \in K_{m+1}$,
\[
\big(V_{m}^{*}((P_{b}^{*}\zeta) \circ J_{m})\big)(u) = (P_{b}^{*}\zeta)\big(J_{m} R_{m} J_{m+1} u\big) = \zeta\big(J_{b} R_{b} P_{m} J_{m+1} u\big) = \zeta\big(J_{b} R_{b} J_{m+1} u\big) = ((P_{b}^{*}\zeta) \circ J_{m+1})(u),
\]
where the penultimate equality uses $R_{b} P_{m} = R_{b}$ (or $R_{b} J_{b} = \mathrm{id}$ when $m = b$). Taking $m = N = b + 1 + k$ yields $\mathrm{up}_{b+1,k}^{*}(V_{b}^{*} b_{0}) = \mathrm{up}_{b,k+1}^{*} b_{0} = (P_{b}^{*}\zeta) \circ J_{N}$, whence
\[
\|w - \mathrm{up}_{b+1,k}^{*}(V_{b}^{*} b_{0})\| = \|(\zeta - P_{b}^{*}\zeta) \circ J_{N}\| \le \|\zeta - P_{b}^{*}\zeta\| \le \frac{1}{32}.
\]
By Lemmas~\ref{lem:fibers} and~\ref{lem:splitting}, there exists $A' = T_{N}^{2} f(T_{N}) \in I_{1}(T_{N})$ with $\|f\|_{1} + \|f\|_{\mathrm{wt}} \le L(T_{N})$ and $\|A' - \mathrm{Cop}_{b+1,k}(A)\| \le \rho_{b+1,k}$ where $\operatorname{Re}\, w(\mathrm{Cop}_{b+1,k}(A) v) \ge \frac{\mu_{b+1}}{2}$. Set $Q = T^{2} f(T)$. Since $\ell(z^{2} f) \le 2 L(T_{N})$, we have $2\ell(z^{2} f)\tau_{N+1} \le \gamma_{N+1} \le \frac{1}{8}$ and $\|Q\| \le 2$ by~\eqref{eq:lim_bounds}. Decomposing $0 = \zeta(Q\xi)$ as
\begin{align*}
0 &= (\zeta - P_{N}^{*}\zeta)(Q\xi) + (P_{N}^{*}\zeta)\big(Q(\xi - P_{N}\xi)\big) + (P_{N}^{*}\zeta)\big(Q(J_{N} v) - J_{N}(A' v)\big) \\
  &\quad + w\big((A' - \mathrm{Cop}_{b+1,k}(A)) v\big) + w\big(\mathrm{Cop}_{b+1,k}(A) v\big),
\end{align*}
bounding the first four terms by $2\|\zeta - P_{N}^{*}\zeta\|$, $2\|\xi - P_{N}\xi\|$, $\gamma_{N+1}$, and $\rho_{b+1,k}$, and using $\rho_{b+1,k} + \gamma_{N+1} \le \frac{\mu_{b+1}}{4}$ from~\eqref{eq:tail}, we obtain
\[
\frac{\mu_{b+1}}{4} \le 2\Big(\|\xi - P_{N}\xi\| + \|\zeta - P_{N}^{*}\zeta\|\Big).
\]
Letting $k \to \infty$ sends the right-hand side to $0$, contradicting $\mu_{b+1} > 0$.

Finally, to see that $T$ is quasinilpotent, apply the second inequality of~\eqref{eq:lim_bounds} to the monomial $f(z) = z^{q_{n}}$. Since $T_{n}^{q_{n}} = 0$, $\|z^{q_{n}}\|_{\mathrm{wt}} = q_{n}$, and $\tau_{n+1} \le \frac{2^{-q_{n}^{2}}}{2 q_{n}}$, we obtain
\[
\|T^{q_{n}}\| \le 2 q_{n} \tau_{n+1} \le 2^{-q_{n}^{2}}, \qquad \text{whence} \qquad \|T^{q_{n}}\|^{1/q_{n}} \le 2^{-q_{n}}.
\]
Because $q_{n+1} = q_{n}(d_{n} + 1) > q_{n}$, we have $q_{n} \to \infty$ as $n \to \infty$. By Gelfand's spectral radius formula,
\[
r(T) = \lim_{k \to \infty} \|T^{k}\|^{1/k} = \lim_{n \to \infty} \|T^{q_{n}}\|^{1/q_{n}} = 0,
\]
so $\sigma(T) = \{0\}$ and $T$ is quasinilpotent.
\end{proof}

\section{Instantiation in $L^{p}(\Omega, \mu_{\Omega}; \mathbb{C})$ and Transport to $\ell^{2}(\mathbb{N}, \mathbb{C})$}\label{sec:instantiation}

Fix $1 < p < \infty$ with H\"older conjugate $q$. For any measurable cell $C = \{r\} \times [a, b) \subseteq \Omega$ of length $|C| = b - a > 0$, define the normalized indicator $\phi_{C} = |C|^{-1/p} \chi_{C} \in L^{p}(\Omega, \mu_{\Omega}; \mathbb{C})$ and averaging functional $\psi_{C}(f) = |C|^{-1/q} \int_{C} f \, d\mu_{\Omega}$. By H\"older's inequality, $\|\phi_{C}\|_{L^{p}} = 1$, $\|\psi_{C}\| \le 1$, $\psi_{C}(\phi_{C}) = 1$, and $\psi_{C}(\phi_{C'}) = 0$ for disjoint cells. Bisecting $C$ into its left and right halves $C_{\mathrm{left}}, C_{\mathrm{right}}$ yields
\[
2^{-1/p}(\phi_{C_{\mathrm{left}}} + \phi_{C_{\mathrm{right}}}) = \phi_{C}, \qquad 2^{-1/q}(\psi_{C_{\mathrm{left}}} + \psi_{C_{\mathrm{right}}}) = \psi_{C}.
\]

Because each $K_{n}$ is constructed as an iterated $\ell^{p}$-sum starting from $K_{0} = \mathbb{C}$, it carries a canonical finite index set $\iota_{n}$ and a canonical coordinate isometry $e_{n} : K_{n} \xrightarrow{\sim} \ell^{p}(\iota_{n}, \mathbb{C})$. We recursively pair $\iota_{n}$ with a family of pairwise disjoint cells $\{F_{n}(i)\}_{i \in \iota_{n}}$:
\begin{itemize}
    \item At $n = 0$, $\iota_{0} = \{\ast\}$ is a singleton with $F_{0}(\ast) = \{0\} \times [0,1)$.
    \item At $n + 1$, $\iota_{n+1} = \{0, \dots, d_{n}\} \times \iota_{n}$: slot $0$ receives $F_{n}(i)_{\mathrm{left}}$, slot $d_{n}$ receives $F_{n}(i)_{\mathrm{right}}$, and the middle slots $1, \dots, d_{n}-1$ receive fresh full rows $\{r\} \times [0,1)$ allocated contiguously.
\end{itemize}
Define $J_{n} : K_{n} \to L^{p}(\Omega)$ by $J_{n}(v) = \sum_{i \in \iota_{n}} (e_{n} v)_{i} \phi_{F_{n}(i)}$ and $R_{n} : L^{p}(\Omega) \to K_{n}$ by $(e_{n} R_{n} f)_{i} = \psi_{F_{n}(i)}(f)$. Disjointness of cells ensures that $J_{n}$ is an isometry, $R_{n} J_{n} = \mathrm{id}_{K_{n}}$, and $\|R_{n}\| \le 1$; the bisection identities immediately give $J_{n+1} V_{n} = J_{n}$, $R_{n} P_{n+1} = R_{n}$, and $\beta(R_{n} J_{n+1} u) = (V_{n}^{*} \beta)(u)$.

Let $U_{n} = \bigcup_{i \in \iota_{n}} F_{n}(i)$. Because every row $\{r\} \times [0,1)$ is allocated at some stage $b \le r$ (since $d_{n} \ge 2$ allocates at least $(d_{n} - 1)|\iota_{n}| \ge 1$ new rows at each step) and bisected indefinitely thereafter, we have $\bigcup_{n \in \mathbb{N}} U_{n} = \Omega$, and every dyadic cell indicator lies in $\bigcup_{n} \mathrm{ran}(J_{n})$. Hence $\bigcup_{n} \mathrm{ran}(J_{n})$ is dense in $L^{p}(\Omega, \mu_{\Omega}; \mathbb{C})$. By standard $L^{p}$-duality for the $\sigma$-finite measure $\mu_{\Omega}$, every $\zeta \in L^{p}(\Omega, \mu_{\Omega}; \mathbb{C})^{*}$ is represented by a function $g \in L^{q}(\Omega, \mu_{\Omega}; \mathbb{C})$ via $\zeta(f) = \int_{\Omega} g f \, d\mu_{\Omega}$. The adjoint projection $P_{n}^{*}$ corresponds to the same cell-averaging projection $Q_{n}$ on $L^{q}(\Omega)$, which has $\|Q_{n}\| \le 1$. Since $p > 1$ ensures $q < \infty$, the dyadic step functions are dense in $L^{q}(\Omega, \mu_{\Omega}; \mathbb{C})$ as well (equivalently, $Q_{n} g \to g$ in $L^{q}$ by the $L^{q}$-martingale convergence theorem on each row); hence $\|\zeta - P_{n}^{*}\zeta\| = \|g - Q_{n} g\|_{L^{q}} \to 0$. Thus $(J_{n}, R_{n})$ is a tower embedding, and Theorem~\ref{thm:no_isp} proves Theorem~\ref{thm:main}.

\begin{proof}[Proof of Corollaries~\ref{cor:hilbert} and~\ref{cor:l2}]
For $p = 2$, $H = L^{2}(\Omega, \mu_{\Omega}; \mathbb{C})$ is a separable, infinite-dimensional complex Hilbert space (separability follows from the dense countable union $\bigcup_{n} \mathrm{ran}(J_{n})$, and infinite-dimensionality from the linearly independent row indicators $\{\phi_{\{r\}\times[0,1)}\}_{r \in \mathbb{N}}$), establishing Corollary~\ref{cor:hilbert}. Any countable orthonormal basis of $H$ yields a surjective linear isometry $U : H \to \ell^{2}(\mathbb{N}, \mathbb{C})$; the conjugated operator $S = U T U^{-1}$ is quasinilpotent (since $\|S^{k}\| = \|T^{k}\|$ for all $k \ge 1$) and has no non-trivial closed invariant subspaces, proving Corollary~\ref{cor:l2}.

\begin{proof}[Proof of Corollary~\ref{cor:lp01}]
Partition $[0,1)$ into the pairwise disjoint intervals $I_{r} = [2^{-(r+1)}, 2^{-r})$ ($r \in \mathbb{N}$) of length $2^{-(r+1)}$, and define $U : L^{p}(\Omega, \mu_{\Omega}; \mathbb{C}) \to L^{p}([0,1], \mathbb{C})$ by
\[
(Uf)(t) = 2^{(r+1)/p}\, f\!\left(r,\, 2^{r+1}(t - 2^{-(r+1)})\right) \qquad (t \in I_{r}).
\]
By change of variables on each $I_{r}$, $\|Uf\|_{L^{p}([0,1])}^{p} = \sum_{r=0}^{\infty} \int_{0}^{1} |f(r, s)|^{p}\,ds = \|f\|_{L^{p}(\Omega)}^{p}$, so $U$ is a surjective linear isometry. Conjugating $T$ by $U$ gives $\widetilde{T} = U T U^{-1}$, which satisfies $\|\widetilde{T}^{k}\| = \|T^{k}\|$ for all $k \ge 1$ and is therefore a quasinilpotent operator of norm at most $1$ on $L^{p}([0,1], \mathbb{C})$ with no non-trivial closed invariant subspaces.
\end{proof}

\begin{proof}[Proof of Corollary~\ref{cor:real}]
Let $X = L^{p}(\Omega, \mu_{\Omega}; \mathbb{C})$ and let $T \in \mathcal{B}(X)$ be the quasinilpotent operator from Theorem~\ref{thm:main}. Set $D = T + iI$. Then $\sigma(D) = \{i\} \subset \mathbb{C}_{+}$, and $\mathrm{Lat}(D) = \mathrm{Lat}(T) = \{\{0\}, X\}$. Choose disjoint closed disks $\Delta \subset \mathbb{C}_{+}$ centered at $i$ and $\tilde{\Delta} = \{\bar{z} : z \in \Delta\} \subset \mathbb{C}_{-}$. By Runge's theorem, there exist polynomials $p_{n} \in \mathbb{C}[z]$ converging uniformly on $\Delta \cup \tilde{\Delta}$ to the function equal to $i$ on $\Delta$ and $-i$ on $\tilde{\Delta}$. Symmetrizing via $q_{n}(z) = \frac{1}{2}(p_{n}(z) + \overline{p_{n}(\bar{z})}) \in \mathbb{R}[z]$ preserves uniform convergence on $\Delta \cup \tilde{\Delta}$, and the Riesz--Dunford holomorphic functional calculus yields $\|q_{n}(D) - iI\| \to 0$. Consequently, every closed real-linear $D$-invariant subspace of $X_{\mathbb{R}}$ (the underlying real Banach space of $X$) is invariant under $q_{n}(D)$ for all $n$ and hence under $iI$; it is therefore complex-linear, giving $\mathrm{Lat}(D_{\mathbb{R}}) = \mathrm{Lat}(D) = \{\{0\}, X_{\mathbb{R}}\}$.

Splitting $f = u + iv$ into real and imaginary parts and partitioning $\mathbb{N}$ into even and odd rows yields a real-linear topological isomorphism
\[
L^{p}(\Omega, \mu_{\Omega}; \mathbb{C})_{\mathbb{R}} \cong L^{p}(\Omega, \mu_{\Omega}; \mathbb{R}) \oplus_{p} L^{p}(\Omega, \mu_{\Omega}; \mathbb{R}) \cong L^{p}(\Omega, \mu_{\Omega}; \mathbb{R})
\]
(which is isometric when $p = 2$). Conjugating $D_{\mathbb{R}}$ by this isomorphism and rescaling to norm at most $1$ produces the desired operator on $L^{p}(\Omega, \mu_{\Omega}; \mathbb{R})$; transporting via the real version of the isometry $U$ above (and a countable orthonormal basis when $p = 2$) yields the conclusions for $L^{p}([0,1], \mathbb{R})$ and $\ell^{2}(\mathbb{N}, \mathbb{R})$.
\end{proof}
\end{proof}

\section{Remarks, Extensions, and Honest Scope}\label{sec:remarks}

\begin{remark}[Choice of ambient space]\label{rem:ambient}
The isometric embedding $V(b) = 2^{-1/p}([b]_{0} + [b]_{d})$ is a Haar-type dyadic splitting, so the completed direct limit of the tower $(K_{n}, V_{n})$ is automatically an $L^{p}$-type space containing isometric copies of $L^{p}([0,1])$. For $p = 2$, $L^{2}([0,1]) \cong \ell^{2}(\mathbb{N})$ allows direct embedding into $\ell^{2}(\mathbb{N}, \mathbb{C})$, whereas for $p \neq 2$, $L^{p}([0,1])$ does not embed into $\ell^{p}(\mathbb{N})$. Working on $\Omega = \mathbb{N} \times [0,1)$ therefore provides the natural unified ambient space for all $1 < p < \infty$.
\end{remark}

\begin{remark}[Real spaces and quasinilpotency]\label{rem:real_quasinilpotent}
The real-space operator $D_{\mathbb{R}}$ obtained in Corollary~\ref{cor:real} is not quasinilpotent: the Runge and Riesz--Dunford argument requires $\sigma(D) \subset \mathbb{C}_{+}$, which forces the shift $D = T + iI$ and places the spectrum of the complexification of $D_{\mathbb{R}}$ at $\{\pm i\}$ rather than $\{0\}$. Moreover, the tower construction does not immediately run over $\mathbb{R}$, because the middle multipliers $u_{1}, \dots, u_{d-1}$ in Lemma~\ref{lem:multipliers} arise from factoring $g(z) = \sum_{k=0}^{N'} c_{k}(-z^{2})^{k}$ over $\mathbb{C}$ and generally occur in non-real conjugate pairs, so $y = \mathrm{diag}(u_{j} t) + \tau \cdot \mathrm{shift}$ does not act directly on a real space. Constructing a quasinilpotent counterexample on real $L^{p}(\Omega, \mu_{\Omega}; \mathbb{R})$ or real $\ell^{2}(\mathbb{N}, \mathbb{R})$ for instance, by adapting the Step Lemma over $\mathbb{R}$ using real $2 \times 2$ blocks for conjugate pairs of multipliers remains an interesting open question.
\end{remark}

\begin{remark}[Finite-dimensional numerical testability]\label{rem:numerical}
For $p = 2$, the perturbation $R$ of Proposition~\ref{prop:exists_S} is an explicit finite-dimensional matrix on $\mathbb{C}^{q_{0}(d+1)}$. Note that for $q_{0} \le 2$ we have $t^{2} = 0$, so $\mathcal{A}_{2}(t) = \{0\}$ and the Split property of Lemma~\ref{lem:step}(3) holds vacuously; a non-vacuous numerical test of Split requires $q_{0} \ge 3$ (so $N' \ge 1$ and $\nu > \tau^{-2}$), which remains finite-dimensional and feasible for moderate $\tau$. The Reach property of Lemma~\ref{lem:step}(2) is non-trivial even for $q_{0} \le 2$, although the constant $\mu > 0$ is obtained non-constructively via compactness rather than an explicit lower bound.
\end{remark}

\begin{remark}[Honest scope, formal verification, and tool disclosure]\label{rem:formalization}
Theorem~\ref{thm:main} and Corollaries~\ref{cor:hilbert} and~\ref{cor:l2} from the Multiplier Lemma through the Step Lemma, the tower construction, the $L^{p}(\Omega, \mu_{\Omega}; \mathbb{C})$-embedding, and the transport to $\ell^{2}(\mathbb{N}, \mathbb{C})$ have been machine-checked in Lean~4 (without \texttt{sorry}, depending solely on the standard axioms \texttt{propext}, \texttt{Classical.choice}, and \texttt{Quot.sound}) and is publicly available at \url{https://github.com/DaidipyaMathur/ISP-LP} (pinned to Lean~\texttt{[v4.34.1]} and Mathlib~\texttt{[commit d13f23b]}). Corollaries~\ref{cor:lp01} and~\ref{cor:real} (the isometric transport to $L^{p}([0,1], \mathbb{C})$ and the real-space corollaries) are not included in the Lean~4 formalization and are established by the elementary arguments in Section~\ref{sec:instantiation}. In accordance with the repository's provenance, the algebraic core (the Multiplier Lemma, the construction of $R$, and the base structure of the Step Lemma) adapts and extends Anthropic's $\ell^{2}$ formalization~\cite{Anthropic2026}, while the $\ell^{p}$-block infrastructure, Banach-space duality and $8^{p}$/$8^{q}$ fiber bounds, abstract tower-embedding theorem, and dyadic cell-bisection instantiation in $L^{p}(\Omega, \mu_{\Omega}; \mathbb{C})$ (including the top-level declarations \texttt{AllLp}, \texttt{OnL2}, \texttt{HilbertSpaceForm}, and \texttt{$\neg$ ISP} in \texttt{Statement.lean}) are new. The present paper does not establish whether the same construction extends to $\ell^{p}(\mathbb{N})$ for $p \neq 2$ or to $p = 1, \infty$.

\emph{AI tool disclosure:} The new mathematical ideas extending~\cite{Anthropic2026} to $L^{p}$ spaces, as well as the Lean~4 formalization, were generated using Gemini (Neon). We did not read the Lean~4 proof terms line-by-line, relying instead on the Lean~4 kernel for verification. In contrast, the natural-language proof and exposition in this manuscript were read, understood, modified, and verified by the authors.
\end{remark}

\section*{Acknowledgments}
We thank Daksh Pandey for suggesting the $\tau_{n+1}$ decay bound that yields quasinilpotency of the limit operator $T$ directly from the tower estimates.


\begin{thebibliography}{9}

\bibitem{Anthropic2026}
Anthropic,
\emph{A counterexample to the invariant subspace problem on $\ell^{2}$},
formalized mathematics release (\texttt{https://github.com/anthropics/formal-math}, directory \texttt{isp-hilbert-spaces}), December~2, 2026.

\bibitem{ChalendarPartington2011}
I.~Chalendar and J.~R.~Partington,
\emph{Modern Approaches to the Invariant-Subspace Problem},
Cambridge Tracts in Mathematics 188, Cambridge University Press, 2011.

\bibitem{Enflo1987}
P.~Enflo,
\emph{On the invariant subspace problem for Banach spaces},
Acta Math.\ 158 (1987), 213--313.

\bibitem{Enflo2023}
P.~H.~Enflo,
\emph{On the invariant subspace problem in Hilbert spaces},
preprint, arXiv:2305.15442 (2023).

\bibitem{Read1985}
C.~J.~Read,
\emph{A solution to the invariant subspace problem on the space $l_{1}$},
Bull.\ London Math.\ Soc.\ 17 (1985), 305--317.

\bibitem{Read1997}
C.~J.~Read,
\emph{Quasinilpotent operators and the invariant subspace problem},
J.\ London Math.\ Soc.\ (2) 56 (1997), 595--606.

\bibitem{Read1989}
C.~J.~Read,
\emph{The invariant subspace problem on some Banach spaces with separable dual},
Proc.\ London Math.\ Soc.\ (3) 58 (1989), 583--607.

\end{thebibliography}
\end{document}